\newif\ifelsevierpreprint
\IfFileExists{elsarticle.cls}{\elsevierpreprinttrue}{}

\ifelsevierpreprint
  \documentclass[final,12pt,3p,nopreprintline]{elsarticle}
\else
  \documentclass[11pt]{article}
  \usepackage[margin=1in]{geometry}
\fi

\usepackage{longtable,caption,multirow,array}
\usepackage{amsmath,amssymb,amsthm,amsopn,amsfonts,mathrsfs,amsbsy,amscd}
\usepackage{booktabs,needspace}
\IfFileExists{lmodern.sty}{\usepackage{lmodern}}{}
\ifelsevierpreprint
  \usepackage{microtype}
\fi
\usepackage[colorlinks=true,linkcolor=blue,citecolor=blue,urlcolor=blue]{hyperref}

\theoremstyle{plain}
\newtheorem{theorem}{Theorem}[section]
\newtheorem{proposition}[theorem]{Proposition}
\newtheorem{lemma}[theorem]{Lemma}
\newtheorem{corollary}[theorem]{Corollary}

\newtheorem{example}[theorem]{Example}

\newtheorem{remark}[theorem]{Remark}

\theoremstyle{definition}

\theoremstyle{plain}
\numberwithin{equation}{section}

\newcommand{\R}{\mathbb R}

\newcommand{\G}{\mathfrak g}
\newcommand{\HH}{\mathfrak h}

\DeclareMathOperator{\Ad}{Ad}
\DeclareMathOperator{\ad}{ad}
\DeclareMathOperator{\Span}{span}

\newcommand{\g}{\G}
\newcommand{\h}{\HH}
\newcommand{\m}{\mathfrak{m}}
\newcommand{\salg}{\mathfrak{s}}
\newcommand{\zalg}{\mathfrak{z}}
\newcommand{\kal}{\mathfrak{k}}
\newcommand{\C}{\mathbb{C}}
\newcommand{\ns}{\nabla^{\mathbf s}}
\newcommand{\nc}{\nabla^{0,1}}
\newcommand{\Ks}{K^{\mathbf s}}
\newcommand{\Kc}{K^{0,1}}
\newcommand{\Lb}{\mathrm L^b}
\newcommand{\adj}{\divideontimes}
\DeclareMathOperator{\tr}{tr}
\DeclareMathOperator{\ric}{ric}
\DeclareMathOperator{\rad}{rad}
\DeclareMathOperator{\End}{End}
\newcommand{\adm}{\ad^{\m}}

\date{}
\ifelsevierpreprint
  \let\startreferences\thebibliography
  \renewcommand{\thebibliography}[1]{\startreferences{#1}\rightskip=0pt plus 4em\relax}
\fi
\ifelsevierpreprint
  \ifdefined\elsparagraph
    \let\paragraph\elsparagraph
  \fi
\fi

\begin{document}
\hypersetup{
	pdftitle={Ricci-flatness and symplectic rigidity on reductive homogeneous spaces},
	pdfauthor={}
}

\ifelsevierpreprint
\begin{frontmatter}
	\fi
	\title{Ricci-flatness and symplectic rigidity on\\ reductive homogeneous spaces}
	\ifelsevierpreprint
		\author[maist,ispits]{Charif Bourzik}
	\ead{bourzikcharif@gmail.com}
	\author[maist]{Othmane Dani}
	\ead{othmanedani@gmail.com}
	\author[maist]{Mehdi Nabil}
	\ead{mehdi1nabil@gmail.com}
	\author[maist]{Abdelhak Abouqateb}
	\ead{a.abouqateb@uca.ma}
	
	\address[maist]{MAIST Laboratory, Faculty of Sciences and Technologies,
		Cadi Ayyad University,\\
		B.P. 549 Gueliz, 40000 Marrakesh, Morocco}
	\address[ispits]{Higher Institute of Nursing and Health Techniques,
		Marrakesh, Morocco}
	\else
	\author{ Charif Bourzik\({}^{1,2}\),\\[2pt] Othmane Dani\({}^{1}\),
		and Mehdi Nabil\({}^{1}\), Abdelhak Abouqateb\({}^{1}\)}
	\maketitle
	\begin{center}
		\small
		\({}^{1}\) MAIST Laboratory, Faculty of Sciences and Technologies,
		Cadi Ayyad University,\\
		B.P. 549 Gueliz, 40000 Marrakesh, Morocco\\
		\({}^{2}\) Higher Institute of Nursing and Health Techniques,
		Marrakesh, Morocco\\[2pt]
		\texttt{a.abouqateb@uca.ma}, \texttt{bourzikcharif@gmail.com}\\
		\texttt{othmanedani@gmail.com}, \texttt{mehdi1nabil@gmail.com}
	\end{center}
	\fi

\begin{abstract}
For a symplectic connection of Ricci type, the curvature depends
linearly on the Ricci tensor, so Ricci-flatness implies flatness.
We study this implication for a family of invariant torsion-free
connections on a reductive symplectic homogeneous space $G/H$,
including the natural symplectic connection and the zero--one
connection. If the Lie algebra of $G$ is reductive or $G/H$ is
compact, Ricci-flatness of one member forces $G/H$ to be an abelian
Lie group and every member to be flat. For an almost effective action
with relatively compact linear isotropy, the implication also holds
for the zero--one connection defined by the Killing-orthogonal
complement. Other complements yield Ricci-flat nonflat examples
with circle isotropy. Their least dimension is four, or six if
geodesic completeness is required.
\end{abstract}

\ifelsevierpreprint
  \end{frontmatter}
\else

\fi
\thispagestyle{empty}

\ifelsevierpreprint
  \setlength{\abovedisplayskip}{6pt plus 2pt minus 2pt}
  \setlength{\belowdisplayskip}{\abovedisplayskip}
  \setlength{\belowdisplayshortskip}{4pt plus 2pt minus 1pt}
  \hypersetup{bookmarksdepth=2}
  \setcounter{tocdepth}{1}
  \begingroup
    \small
    \tableofcontents
  \endgroup
  \clearpage
\else
  \clearpage
  \tableofcontents
\fi

\section{Introduction and statement of the results}\label{sec:intro}

Alekseevskii and Kimel'fel'd \cite{AK} proved that every Ricci-flat
homogeneous Riemannian manifold is flat. Recently, an algebraic proof was given in 
\cite{BDNA}. The purpose of the present paper is to investigate the same question
for two invariant connections on a reductive symplectic homogeneous
space, namely the natural symplectic connection $\ns$ and the zero-one
connection $\nc$ introduced in \cite{AD}.

Let $G$ be a connected Lie group, $H$ a closed subgroup and $\Omega$
a $G$-invariant symplectic form on $G/H$. Write $\g$ and $\h$ for
the Lie algebras of $G$ and $H$. A reductive presentation amounts
to a choice of an $\Ad(H)$-invariant complement $\m$ to $\h$ in $\g$.
For this choice, the family introduced by Abouqateb and Dani
\cite{AD} contains two distinguished connections. The natural
symplectic connection $\ns$ is torsion-free and preserves $\Omega$.
The zero-one connection $\nc$ is also torsion-free and extends the
canonical flat affine connection of a symplectic Lie group.
In general $\nc$ need not preserve $\Omega$.

In dimension at least four, the curvature of a symplectic connection
splits as $R=E_{\ric}+W$, where $E_{\ric}$ depends linearly on the
Ricci tensor and $W$ is the symplectic Weyl tensor \cite{BCGRS}.
If the Ricci tensor vanishes, then $R=W$. For a connection
\emph{of Ricci type}, $W$ vanishes by definition. Thus Ricci-flatness
implies flatness in this class.

Cahen, Gutt, Horowitz and Rawnsley \cite{CGHR} studied invariant
symplectic connections of Ricci type on homogeneous spaces.
The natural symplectic connection $\ns$ need not be of Ricci type.
Indeed, in Example~\ref{ex:family} with $t=-1$, its Ricci tensor
vanishes while its symplectic Weyl tensor is nonzero
(see \hyperref[app:ricci]{Appendix~A}). We therefore ask under
what conditions on $G/H$ and the reductive complement the vanishing
of $\ric^{\mathbf s}$ forces $W$ to vanish.
For $\nc$ the question requires a separate argument, since the
symplectic curvature decomposition need not apply.

The case $H=\{e\}$ already separates the two connections. Let
$x\cdot y$ denote the canonical left-symmetric product, defined by
$\omega(x\cdot y,z)=-\omega(y,[x,z])$, where $\omega=\Omega_e$.
On left-invariant vector fields one has
\[
 (\nc)_x(y)=x\cdot y,\qquad
 (\ns)_x(y)=\frac13\big([x,y]+x\cdot y\big)
         =\frac23\,x\cdot y-\frac13\,y\cdot x .
\]
The last expression identifies $\ns$ with the connection studied
by Benayadi and Boucetta in \cite{BB}. It is Ricci-flat on
every nilpotent symplectic Lie group, although the curvature can be
nonzero \cite[Example~4.9]{AD}. Flatness of $\ns$ forces the Lie
algebra to be nilpotent \cite{BEL}, and its nilpotency class is then
at most four \cite{BDNAflat}. For $\nc$, a Ricci-flat nonflat example
must have nontrivial infinitesimal isotropy.

\subsection{The family of connections and the algebraic criterion}

We begin with the infinitesimal data. Let $\g$ be a
finite-dimensional real Lie algebra, $\h$ a subalgebra of $\g$, and
\[
 \g=\h\oplus\m,\qquad [\h,\m]\subseteq\m
\]
a fixed reductive decomposition. We denote the corresponding
projections of $x$ by $x_\h$ and $x_\m$. Let $\omega$ be a nondegenerate alternating
form on $\m$ satisfying
\begin{align}
 \omega([a,x],y)+\omega(x,[a,y])&=0,\label{eq:inv}\\
 \omega([x,y]_\m,z)+\omega([y,z]_\m,x)+\omega([z,x]_\m,y)&=0
 \label{eq:closed}
\end{align}
for $a\in\h$ and $x,y,z\in\m$. Equivalently, the extension of
$\omega$ to $\g$ by zero on $\h$ is a two-cocycle with radical $\h$.

For each $b\in\R$, the form $\omega$ determines a product $\Lb$ on
$\m$ by
\begin{equation}\label{eq:product}
 \omega\big(\Lb_x(y),z\big)=\frac{1-b}{2}\,\omega([x,y]_\m,z)
                         +b\,\omega([x,z]_\m,y).
\end{equation}
Subtracting the same formula with $x$ and $y$ interchanged and
using \eqref{eq:closed} gives $\Lb_x(y)-\Lb_y(x)=[x,y]_\m$.
The curvature and Ricci tensor associated with this product are
\begin{align}
 K^b(x,y)(z)&=[\Lb_x,\Lb_y](z)-\Lb_{[x,y]_\m}(z)-[[x,y]_\h,z],
 \label{eq:curv}\\
 \ric^b(x,y)&=\tr\big(z\mapsto K^b(x,z)(y)\big).\label{eq:ricci}
\end{align}
Our Ricci convention is that of \cite{AD}. Reversing the first two
curvature arguments, as in \cite{BDNA}, changes only the sign.

For the homogeneous space considered above, $\omega=\Omega_{eH}$ under the
identification $T_{eH}(G/H)\simeq\m$. Then \eqref{eq:inv} and
\eqref{eq:closed} express infinitesimal isotropy invariance and
closedness, respectively. The product \eqref{eq:product} is
$\Ad(H)$-equivariant. By Nomizu's correspondence \cite{Nom}, it
defines the invariant torsion-free connection
\[
 \nabla^b:=\nabla^{(1-b)/2,b},\qquad
 \nabla^{1/3}=\ns,\qquad \nabla^1=\nc ,
\]
where the pair of superscripts refers to the parameters
in \cite{AD}. Equations \eqref{eq:curv} and \eqref{eq:ricci}
give the curvature and Ricci tensor of $\nabla^b$ at $eH$.

A reductive decomposition is a condition on the pair $(\g,\h)$.
In our first result we require in addition that $\g$ itself be
reductive, that is, the direct sum of its center and a semisimple
ideal. The complement $\m$ can be chosen arbitrarily among
$\h$-invariant complements.

\begin{theorem}\label{th:main}
Let $\g=\h\oplus\m$ be a reductive decomposition and let $\omega$ be
a nondegenerate alternating form on $\m$ satisfying \eqref{eq:inv} and
\eqref{eq:closed}. Assume that $\g$ is a reductive Lie algebra.
Then the following assertions are equivalent.
\begin{enumerate}
 \item[\textnormal{(i)}] $\ric^b=0$ for some $b\in\R$.
 \item[\textnormal{(ii)}] $[\g,\g]\subseteq\h$.
 \item[\textnormal{(iii)}] $K^b=0$ for every $b\in\R$.
\end{enumerate}
\end{theorem}

The essential point is that a single Ricci tensor detects the
entire semisimple ideal $[\g,\g]$. The proof uses a contraction
of $\ric^b$ over the directions in this ideal that are transverse
to $\h$. Although $\Lb$ depends on $\omega$, the contraction can be
expressed entirely in terms of the bracket and the Killing form.
We can therefore evaluate it on a compact real form, where it has
a definite sign unless $[\g,\g]\subseteq\h$.

The same conclusion holds when the quotient is compact. In that
case we first pass to the effective action and prove that its Lie
algebra is reductive.

\begin{corollary}\label{cor:geom}
Let $(G/H,\Omega)$ be a reductive symplectic homogeneous space.
Suppose that the Lie algebra of $G$ is reductive or that $G/H$ is
compact. If $\nabla^b$ is Ricci-flat for some $b\in\R$, then $H$
contains the commutator subgroup of $G$. In particular, $G/H$ is
an abelian Lie group, $\Omega$ is translation-invariant and all the
connections $\nabla^b$ coincide with the standard flat connection
of this group.
\end{corollary}

Consequently, under either hypothesis of Corollary~\ref{cor:geom},
\[
 \ric^{\mathbf s}=0
 \quad\Longleftrightarrow\quad \Ks=0
 \quad\Longleftrightarrow\quad \Kc=0
 \quad\Longleftrightarrow\quad \ric^{0,1}=0 .
\]
In particular, if $G$ is semisimple and $\dim(G/H)>0$, no member
of the family is Ricci-flat. In the compact case, Ricci-flatness of
one member makes $G/H$ a symplectic torus. This extends the compact
case of \cite[Theorem~1.2]{AD}, where flatness of $\nc$ is assumed.

\subsection{The isotropy representation and the choice of complement}

We now allow $\g$ to be nonreductive and concentrate on $\nc$.
By \cite[Proposition~3.3]{AD}, its flatness is equivalent to
$[[\m,\m]_\h,\m]=0$. For an almost effective action, meaning that
the kernel of the action is discrete, this says precisely that $\m$
is an ideal of $\g$ \cite[Theorem~3.5]{AD}. Can one recover this
condition from the Ricci tensor alone?

There are two ingredients in the answer. The first is the linear
isotropy, namely the action of $H$ on $\g/\h$, identified with
$\Ad(H)|_\m$. The second is the projected bracket
$(x,y)\mapsto[x,y]_\m$. Although the isotropy representation is
intrinsic to the action, this bracket depends on the complement.
In particular, the Jacobi identity in $\g$ need not descend to
the projected bracket.

\begin{theorem}\label{th:zero}
Let $(G/H,\Omega)$ be a reductive symplectic homogeneous space.
Suppose that $\Ad(H)|_\m$ has compact closure and that the projected
bracket $(x,y)\mapsto[x,y]_\m$ satisfies the Jacobi identity. Then
$\nc$ is Ricci-flat if and only if it is flat.
\end{theorem}

When the projected bracket satisfies Jacobi, the curvature reduces
to $\Kc(x,y)(z)=-[[x,y]_\h,z]$. Relative compactness makes these
operators skew-adjoint for an invariant inner product. Removing
this hypothesis permits the following example, in which the
projected bracket still satisfies Jacobi.

\begin{proposition}\label{prop:exist}
There exists a simply connected four-dimensional reductive symplectic
homogeneous space $G/H$, with $G$ two-step nilpotent and $\dim(H)=1$,
such that every connection $\nabla^b$, $b\in\R$, is geodesically
complete and Ricci-flat, and $K^b\ne0$ for every $b\in\R$.
Four is the least possible dimension of such a space.
\end{proposition}

Conversely, if the linear isotropy has compact closure, can we
dispense with the Jacobi identity in Theorem~\ref{th:zero}?
For one distinguished complement the answer is affirmative.
Denote by $\kappa_\g$ the Killing form of $\g$.

\begin{theorem}\label{th:orthogonal}
Let $(G/H,\Omega)$ be a reductive symplectic homogeneous space.
Suppose that $G$ acts almost effectively and that the linear
isotropy has compact closure. Then $\kappa_\g|_\h$ is negative
definite. For the connection $\nc$ defined by the reductive
complement $\m=\h^{\perp_{\kappa_\g}}$ one has
\[
 \ric^{0,1}=0\quad\Longleftrightarrow\quad \Kc=0
 \quad\Longleftrightarrow\quad [\m,\m]\subseteq\m .
\]
\end{theorem}

Nondegeneracy on $\h$ suffices to define this complement even if
$\kappa_\g$ is degenerate on $\g$. The examples below show what
can happen when we change the complement while keeping $G$, $H$
and $\Omega$ fixed.

\begin{proposition}\label{prop:sharp}
Among reductive symplectic homogeneous spaces with relatively
compact linear isotropy for which $\nc$ is Ricci-flat and nonflat,
the least dimension is four. If $\nc$ is also required to be
geodesically complete, the least dimension is six. Both bounds
are attained on simply connected spaces with $H=\mathrm{SO}(2)$.
\end{proposition}

In Example~\ref{ex:fourcircle}, two nonzero contributions to the
Ricci tensor cancel for exactly one complement in a one-parameter
family. In Example~\ref{ex:sixcircle}, the two contributions vanish
separately for every parameter. The geodesic equation explains the
difference in the dimension bounds. In dimension four a nonflat
Ricci-flat example with relatively compact linear isotropy must have
a two-dimensional subspace fixed by the infinitesimal isotropy.
On that subspace the geodesic equation reduces to a system containing
$\dot u=u^2$, which precludes completeness.

Section~\ref{sec:prelim} establishes the trace identity used in
Section~\ref{sec:proof} to prove Theorem~\ref{th:main} and
Corollary~\ref{cor:geom}. Section~\ref{sec:zero} treats the case
of a projected Lie bracket. Section~\ref{sec:without} derives a
Ricci formula valid for any complement and proves
Theorem~\ref{th:orthogonal} and Proposition~\ref{prop:sharp}.

\section{Preliminaries and a trace identity}\label{sec:prelim}

Let $\g=\h\oplus\m$ and $\omega$ be as in Section~\ref{sec:intro}.
In this section we assume that $\g$ admits a nondegenerate symmetric
bilinear form $Q$ such that
\begin{equation}\label{eq:Q}
 Q([x,y],z)=Q(x,[y,z])\quad(x,y,z\in\g),
 \qquad Q(\h,\m)=0 .
\end{equation}
Both restrictions $Q|_\h$ and $Q|_\m$ are then nondegenerate.
The form $Q$ may be indefinite.

For a bilinear form $\beta$ on $\m$, denote by $\tr_{Q|_\m}(\beta)$
its contraction with the inverse of $Q|_\m$. Thus, if
$\{e_1,\ldots,e_d\}$ and $\{e^1,\ldots,e^d\}$ are two bases of
$\m$ dual with respect to $Q$, then
\[
 \tr_{Q|_\m}(\beta)=\sum_{i=1}^d\beta(e_i,e^i).
\]
To avoid signature factors, we shall sometimes extend the tensors
complex bilinearly and take a $Q$-orthonormal basis of $\m_\C$.
In that case the contraction is $\sum_i\beta(e_i,e_i)$. No complex
conjugation enters this formula.

The following identity is the main result of this section.

\begin{theorem}\label{th:trace}
Suppose that $Q$ satisfies \eqref{eq:Q} and let $\{e_1,\ldots,e_d\}$ be a
$Q$-orthonormal basis of $\m_\C$. Then, for every $b\in\R$,
\begin{equation}\label{eq:trace}
\begin{aligned}
 \tr_{Q|_\m}(\ric^b)
 ={}&-\frac{1+3b^2}{4}
       \sum_{i,j=1}^d Q([e_i,e_j]_\m,[e_i,e_j]_\m)\\
    &-\sum_{i,j=1}^d Q([e_i,e_j]_\h,[e_i,e_j]_\h).
\end{aligned}
\end{equation}
In particular, this contraction is independent of the choice of
$\omega$ satisfying \eqref{eq:inv} and \eqref{eq:closed}.
\end{theorem}

When $Q$ is positive definite we can take a real orthonormal basis.
The two sums on the right of \eqref{eq:trace} are then sums of squares,
both with strictly negative coefficients.
For $b=1$ it is simply $-\sum_{i,j}\|[e_i,e_j]\|^2$. For $b=1/3$
the coefficient of the first sum is $-1/3$. The issue for a
noncompact semisimple Lie algebra is that the negative Killing form
need not be positive definite. The independence of $\omega$ in
Theorem~\ref{th:trace} will allow us to evaluate the two sums using a
compact real form.

For $x\in\m$ set $\adm_x(y)=[x,y]_\m$, and denote by $F^\adj$ the
adjoint of an endomorphism $F$ of $\m$ with respect to $\omega$,
so that
\[
 \omega\big(F^\adj(y),z\big)=\omega\big(y,F(z)\big).
\]
With this notation, \eqref{eq:product} reads
\begin{equation}\label{eq:product-oper}
 \Lb_x=\frac{1-b}{2}\adm_x-b(\adm_x)^\adj.
\end{equation}
We first compute the diagonal values of the Ricci tensor.
The next lemma uses unimodularity alone and does not require
the form $Q$. It will apply before we pass to an orthogonal
complement in Section~\ref{sec:proof}.

\begin{lemma}\label{lem:diag}
If $\g$ is unimodular, then for all $x\in\m$ one has
\begin{equation}\label{eq:diag}
\begin{aligned}
 \ric^b(x,x)={}&\frac{1+2b+5b^2}{4}\tr\big(\adm_x\circ\adm_x\big)\\
 &+b(1+b)\tr\big(\adm_x\circ (\adm_x)^\adj\big)\\
 &-\tr\big(z\mapsto [[x,z]_\h,x]\big).
\end{aligned}
\end{equation}
\end{lemma}

\begin{proof}
For fixed $x$, the torsion identity gives
$\Lb_z(x)=(\Lb_x-\adm_x)(z)$. We apply \eqref{eq:curv} to $x$,
keeping $z$ as the variable. This gives
\begin{align*}
 K^b(x,z)(x)
 ={}&\big(\Lb_x\circ(\Lb_x-\adm_x)\big)(z)
     -\big(\Lb_{\Lb_x(x)}-\adm_{\Lb_x(x)}\big)(z)\\
    &-\big((\Lb_x-\adm_x)\circ\adm_x\big)(z)-[[x,z]_\h,x].
\end{align*}
For $v\in\m$ the $\h$-diagonal block of $\ad_v$ is zero since
$[v,\h]\subseteq\m$. Hence $\tr(\adm_v)=\tr(\ad_v)=0$.
As $\tr(F^\adj)=\tr(F)$, equation~\eqref{eq:product-oper} implies
$\tr(\Lb_v)=0$ as well. Taking $v=\Lb_x(x)$ shows that the
second term in the first line has zero trace. In the first term,
cyclicity moves $\Lb_x$ to the right of $\Lb_x-\adm_x$.
Combining it with the first term of the second line gives
\[
 \ric^b(x,x)=\tr\big((\Lb_x-\adm_x)\circ(\Lb_x-\adm_x)\big)
             -\tr\big(z\mapsto[[x,z]_\h,x]\big).
\]
Now
$\Lb_x-\adm_x=-\frac{1+b}{2}\adm_x-b(\adm_x)^\adj$.
Expanding the square and using
$\tr\big(F^\adj\circ F^\adj\big)=\tr(F\circ F)$ proves \eqref{eq:diag}.
\end{proof}

Only the mixed trace in \eqref{eq:diag} still involves the
symplectic form. Its value at a single vector may depend on
$\omega$. The dependence disappears after contraction.

\begin{lemma}\label{lem:average}
Under the hypotheses of Theorem~\ref{th:trace} one has
\begin{equation}\label{eq:average}
 \sum_{i=1}^d\tr\big(\adm_{e_i}\circ (\adm_{e_i})^\adj\big)
  =\frac12\sum_{i,j=1}^d Q([e_i,e_j]_\m,[e_i,e_j]_\m).
\end{equation}
\end{lemma}

\begin{proof}
Let $\sigma$ be the extension of $\omega$ by zero on $\h$.
Define $W\in\End(\g)$ by $Q\big(W(x),y\big)=\sigma(x,y)$. The cocycle
identity and \eqref{eq:Q} yield
\begin{align*}
 Q\big(W([x,y]),z\big)
 &=\sigma(x,[y,z])+\sigma(y,[z,x])\\
 &=Q\big([W(x),y]+[x,W(y)],z\big).
\end{align*}
Thus $W$ is a derivation of $\g$. Since $W$ is skew-adjoint for
$Q$ and $\ker(W)=\h$, one has
$\operatorname{im}(W)=(\ker(W))^{\perp_Q}=\m$. In particular,
$W|_\m$ has trivial kernel and maps $\m$ onto itself. We use $W$
also for this restriction. Projecting the derivation identity onto
$\m$ and using $W(\h)=0$ gives
\begin{equation}\label{eq:der}
 W\big([x,y]_\m\big)=[W(x),y]_\m+[x,W(y)]_\m,\qquad x,y\in\m.
\end{equation}

By \eqref{eq:Q}, $\adm_x$ is skew-adjoint for $Q|_\m$. Its adjoint
with respect to $\omega$ is therefore
$(\adm_x)^\adj=-W^{-1}\circ\adm_x\circ W$. It follows that
\begin{align*}
 \sum_i\tr\big(\adm_{e_i}\circ (\adm_{e_i})^\adj\big)
 &=-\sum_{i,j} Q\Big(
 \big(\adm_{e_i}\circ W^{-1}\circ\adm_{e_i}\circ W\big)(e_j),e_j\Big)\\
 &=\sum_{i,j}Q\Big([e_i,e_j]_\m,
 W^{-1}\big([e_i,W(e_j)]_\m\big)\Big).
\end{align*}
Interchanging $i$ and $j$ in the last sum replaces $[e_i,W(e_j)]_\m$
by $[W(e_i),e_j]_\m$. Taking the average of the two expressions gives
\[
 \frac12\sum_{i,j}Q\Big([e_i,e_j]_\m,
 W^{-1}\big([e_i,W(e_j)]_\m+[W(e_i),e_j]_\m\big)\Big).
\]
Equation~\eqref{eq:der} now gives \eqref{eq:average}.
\end{proof}

\begin{proof}[Proof of Theorem~\ref{th:trace}]
Each $\ad_x$ is skew-adjoint for $Q$, so $\g$ is unimodular.
For the first and last terms in Lemma~\ref{lem:diag} we have
\begin{align*}
 \sum_i\tr\big(\adm_{e_i}\circ\adm_{e_i}\big)
  &=-\sum_{i,j}Q([e_i,e_j]_\m,[e_i,e_j]_\m),\\
 \sum_{i,j}Q([[e_i,e_j]_\h,e_i],e_j)
  &=\sum_{i,j}Q([e_i,e_j]_\h,[e_i,e_j]_\h).
\end{align*}
For the middle term we use Lemma~\ref{lem:average}. The coefficient
of the first sum in \eqref{eq:trace} is consequently
\[
 -\frac{1+2b+5b^2}{4}+\frac{b(1+b)}{2}
 =-\frac{1+3b^2}{4},
\]
as required.
\end{proof}

\begin{remark}\label{rem:compact}
If $G$ is compact and $\m=\h^\perp$ for an $\Ad(G)$-invariant
inner product, Theorem~\ref{th:trace} already proves the desired
rigidity. Indeed $\ric^b=0$ forces both projections of every bracket
$[e_i,e_j]$ to vanish. Then $[\m,\m]=0$ and invariance gives
$Q([\h,\m],\m)=0$, whence $[\h,\m]=0$. For the two distinguished
connections one can also recover \eqref{eq:trace} by contracting
the formulas in \cite[Propositions 5.2 and 5.3]{AD}.
\end{remark}

\section{Proofs of the main theorem and its geometric consequences}
\label{sec:proof}

\subsection{Reduction to the semisimple ideal}
Assume that $\g$ is a reductive Lie algebra. We write
\[
 \g=\zalg\oplus\salg,\qquad
 \zalg=\zalg(\g),\qquad \salg=[\g,\g],
\]
and denote by $Q=-\kappa_{\salg}$ the negative of the Killing form
of $\salg$. If $\salg=0$, the assertions of Theorem~\ref{th:main}
are immediate. In the remaining case we shall apply
Theorem~\ref{th:trace} to an orthogonal decomposition of $\salg$
determined by $\omega$.

\begin{lemma}\label{lem:decomp}
Let $\sigma$ be the extension of $\omega$ to $\g$ by zero on $\h$.
There is an element $a\in\salg$ such that, on putting
$\kal=\{x\in\salg\mid [a,x]=0\}$ and $E=[a,\salg]$, one has
\begin{align}
 \sigma(x,y)&=Q([a,x],y),\quad x,y\in\salg,\label{eq:a}\\
 \h&=(\h\cap\zalg)\oplus\kal,\qquad
 \salg=\kal\oplus E,\qquad E=\kal^{\perp_Q}.\label{eq:decomp}
\end{align}
Moreover $E=\m\cap\salg$ and
\[
 \m=E\oplus T,\qquad T=\m\cap(\zalg\oplus\kal),
\]
where $\omega(E,T)=0$, $[\h,T]=[T,T]=0$ and $[T,E]\subseteq E$.
\end{lemma}

\begin{proof}
The cocycle identity gives $\sigma(\zalg,[\salg,\salg])=0$.
Since $\salg$ is perfect, $\sigma(\zalg,\salg)=0$. By Whitehead's
second lemma the restriction of $\sigma$ to $\salg$ is a coboundary.
Nondegeneracy and invariance of $Q$ give a unique $a\in\salg$ with
\[
 \sigma(x,y)=Q(a,[x,y])=Q([a,x],y),\qquad x,y\in\salg .
\]
The radical of this restriction is $\kal$. As the radical of
$\sigma$ is $\h$ and the mixed terms vanish, we obtain the asserted
decomposition of $\h$.

In particular, $a\in\h$ and $[a,\h]=0$. This is where the reductive
decomposition of $\g$ enters the argument. Indeed,
\[
 E=[a,\salg]=[a,\g]=[a,\m]\subseteq\m ,
\]
so $E\cap\kal=0$. Rank-nullity applied to $\ad_a|_\salg$ gives
$\salg=\kal\oplus E$. Invariance of $Q$ implies $Q(\kal,E)=0$.
Since $Q$ is nondegenerate on $\salg$, the two complementary
orthogonal summands are nondegenerate. For $x\in\m\cap\salg$ write
$x=u+v$ with $u\in\kal$ and $v\in E$. Then $u=x-v$ belongs to
$\h\cap\m=0$, proving $E=\m\cap\salg$.

The splitting $\g=E\oplus(\zalg\oplus\kal)$ now gives $\m=E\oplus T$.
Equation~\eqref{eq:a} and $\sigma(\zalg,\salg)=0$ show that
$\omega(E,T)=0$. Since $[\h,T]\subseteq\m\cap\kal=0$, the
$\kal$-component of each element of $T$ belongs to the center of
$\kal$. It follows that $[T,T]=0$. Finally $[\kal,E]\subseteq E$
by Jacobi, and hence $[T,E]\subseteq E$.
\end{proof}

The decomposition $\salg=\kal\oplus E$ is reductive, and
$\omega|_{E\times E}$ is a symplectic form satisfying
\eqref{eq:inv} and \eqref{eq:closed} for this decomposition. Denote
by $\ric^b_E$ its Ricci tensor, computed by taking the trace over
$E$. The next lemma explains why taking the trace over the larger
space $\m$ gives the same result on the diagonal of $E$.

\begin{lemma}\label{lem:reduction}
For every $x\in E$ and every $b\in\R$ one has
\[
                    \ric^b(x,x)=\ric^b_E(x,x).
\]
\end{lemma}

\begin{proof}
Both $\g$ and $\salg$ are unimodular. We compare the three terms
of \eqref{eq:diag}. For $x\in E$, we write $\adm_x$ in block form relative to $\m=E\oplus T$ as
\[
 \adm_x=\begin{pmatrix}\ad^E_x&U_x\\ 0&0\end{pmatrix},
 \qquad \ad^E_x(y)=[x,y]_E,\quad U_x(t)=[x,t].
\]
Indeed $[x,E]\subseteq\salg=\kal\oplus E$ and $[x,T]\subseteq E$.
Thus $\tr(\adm_x\circ\adm_x)=\tr(\ad^E_x\circ\ad^E_x)$.

We claim that $U_x(T)$ is isotropic in $E$. For $t,t'\in T$, the
restrictions of $\ad_t$ and $\ad_{t'}$ to $E$ commute, since
$[T,T]=0$. Each is skew-adjoint for $\omega|_{E\times E}$ because the
$\zalg$-components of $t,t'$ act trivially and their
$\kal$-components belong to $\h$. The composition of two commuting
skew-adjoint maps is self-adjoint. For a self-adjoint map $F$ on
a symplectic space,
$\omega(x,F(x))=\omega(F(x),x)=-\omega(x,F(x))$. Hence
\[
 \omega\big(U_x(t),U_x(t')\big)
  =\omega([t,x],[t',x])=-\omega(x,[t,[t',x]])=0 .
\]
Define $U_x^\adj\colon E\to T$ by
$\omega(U_x^\adj(y),t)=\omega(y,U_x(t))$. The preceding identity
and nondegeneracy on $T$ give $U_x^\adj\circ U_x=0$. Since
$\omega(E,T)=0$, we have
\[
 (\adm_x)^\adj=
  \begin{pmatrix}(\ad^E_x)^\adj&0\\ U_x^\adj&0\end{pmatrix}.
\]
Taking the trace of the product and using
$\tr_E(U_x\circ U_x^\adj)=\tr_T(U_x^\adj\circ U_x)$ yields
\begin{align*}
 \tr\big(\adm_x\circ (\adm_x)^\adj\big)
 &=\tr\big(\ad^E_x\circ (\ad^E_x)^\adj\big)+\tr(U_x^\adj\circ U_x)\\
 &=\tr\big(\ad^E_x\circ (\ad^E_x)^\adj\big).
\end{align*}
Finally $z\mapsto [[x,z]_\h,x]$ vanishes on $T$ and coincides on
$E$ with $z\mapsto [[x,z]_\kal,x]$. Thus all three terms agree.
\end{proof}

To use \eqref{eq:trace}, we need a basis of $E_\C$ for which both
projections of the brackets have nonnegative squared length.
A compact real form of $\salg_\C$ makes $Q$ positive definite,
but one must also ensure that the projections onto $\kal_\C$ and
$E_\C$ preserve this real form. The next lemma gives precisely
this compatibility.

\needspace{16\baselineskip}
\begin{lemma}\label{lem:compactform}
The element $a$ of Lemma~\ref{lem:decomp} is semisimple.
There is a compact real form $\mathfrak u$ of $\salg_\C$ for which
\[
 \mathfrak u=(\mathfrak u\cap\kal_\C)\oplus
              (\mathfrak u\cap E_\C),
\]
and the two summands have complexifications $\kal_\C$ and $E_\C$,
respectively.
\end{lemma}

\begin{proof}
Recall that $\kal_\C=\ker(\ad_a)$ and $E_\C=[a,\salg_\C]$.
By Lemma~\ref{lem:decomp}, these are complementary and orthogonal
for the complex bilinear extension of $Q$. In particular,
$Q|_{\kal_\C}$ is nondegenerate.

We first show that $a$ is semisimple. Write $a=a_s+a_n$ for its
Jordan decomposition in $\salg_\C$. Since $[a_s,a_n]=0$, we have
$a_n\in\kal_\C$. For $x\in\kal_\C$, the endomorphism $\ad_x$
commutes with $\ad_a$ and hence with its nilpotent part
$\ad_{a_n}$. Indeed, the latter is a polynomial in $\ad_a$.
The composition $\ad_{a_n}\circ\ad_x$ is therefore nilpotent, so
\[
 Q(a_n,x)=-\tr\big(\ad_{a_n}\circ\ad_x\big)=0
                    \qquad (x\in\kal_\C).
\]
Nondegeneracy on $\kal_\C$ gives $a_n=0$.

Choose a Cartan subalgebra $\mathfrak t$ of $\salg_\C$ containing
$a$. On the root space $(\salg_\C)_\alpha$, the map $\ad_a$
acts by multiplication by $\alpha(a)$, and it vanishes on
$\mathfrak t$. Taking its kernel and image gives
\[
 \kal_\C=\mathfrak t\oplus
       \bigoplus_{\alpha(a)=0}(\salg_\C)_\alpha,\qquad
 E_\C=\bigoplus_{\alpha(a)\ne0}(\salg_\C)_\alpha .
\]

Use the compact real form $\mathfrak u$ constructed from this
Cartan subalgebra and a choice of positive roots
\cite[Chapter VI]{Knapp}. Its conjugation $\tau$ preserves
$\mathfrak t$ and maps $(\salg_\C)_\alpha$ onto
$(\salg_\C)_{-\alpha}$. Indeed, with the usual normalization of
the root vectors, $X_\alpha-X_{-\alpha}$ and
$i(X_\alpha+X_{-\alpha})$ belong to $\mathfrak u$, so
$\tau(X_\alpha)=-X_{-\alpha}$. Since $(-\alpha)(a)=-\alpha(a)$, each of
the two sums above is $\tau$-stable. In particular, if $x+y\in
\mathfrak u$ with $x\in\kal_\C$ and $y\in E_\C$, uniqueness of
the decomposition gives $\tau(x)=x$ and $\tau(y)=y$. This proves
the asserted real direct sum.

Finally, for either summand $V=\kal_\C$ or $V=E_\C$ and each
$v\in V$, both terms in parentheses in
\[
 v=\left(\frac{v+\tau(v)}2\right)
      +i\left(\frac{v-\tau(v)}{2i}\right)
\]
belong to $\mathfrak u\cap V$. Thus $V$ is the complexification
of $\mathfrak u\cap V$, as claimed.
\end{proof}

\begin{proof}[Proof of Theorem~\ref{th:main}]
Suppose that $\ric^b=0$ for some $b\in\R$. By
Lemma~\ref{lem:reduction}, $\ric^b_E(x,x)=0$ for every $x\in E$.
Polarization shows that the symmetric part of $\ric^b_E$
vanishes. Its alternating part has zero contraction against the
symmetric form $Q|_E$. Hence $\tr_{Q|_E}(\ric^b_E)=0$, and this
scalar is unchanged by complexification.

Let $\mathfrak u$ be as in Lemma~\ref{lem:compactform} and choose
a $Q$-orthonormal basis $u_1,\ldots,u_d$ of $\mathfrak u\cap E_\C$.
Such a basis exists because $Q=-\kappa_{\salg}$ is positive definite
on $\mathfrak u$. It is also a complex basis of $E_\C$.
Theorem~\ref{th:trace}, applied to $\salg=\kal\oplus E$, yields
\begin{equation}\label{eq:sum}
 0=\frac{1+3b^2}{4}\sum_{i,j}\|[u_i,u_j]_{E_\C}\|_Q^2
            +\sum_{i,j}\|[u_i,u_j]_{\kal_\C}\|_Q^2 .
\end{equation}
By Lemma~\ref{lem:compactform}, the two projections of each
$[u_i,u_j]$ lie in $\mathfrak u$, where $\|v\|_Q^2=Q(v,v)$ is
positive for $v\ne0$. Only the bracket and $Q$ occur in the two
sums. In particular, we need no reality condition on the restriction
of the complexified form $\omega$ to $\mathfrak u\cap E_\C$.

Both coefficients in \eqref{eq:sum} are positive. Thus
$[u_i,u_j]=0$ for all $i,j$. By complex bilinearity,
$[E_\C,E_\C]=0$ and hence $[E,E]=0$. Since
$[\kal,E]\subseteq E$, the space $E$ is an abelian ideal of the
semisimple algebra $\salg$. Hence $E=0$ and
$[\g,\g]=\salg=\kal\subseteq\h$. This proves \textnormal{(i)}
$\Rightarrow$ \textnormal{(ii)}.

If $[\g,\g]\subseteq\h$, then $[\m,\m]_\m=0$ and
$[\h,\m]\subseteq\h\cap\m=0$. Equation~\eqref{eq:product} gives
$\Lb=0$, and \eqref{eq:curv} gives $K^b=0$ for every $b$. Finally,
\textnormal{(iii)} $\Rightarrow$ \textnormal{(i)} follows by
contraction.
\end{proof}

\begin{remark}\label{rem:bound}
The same argument gives a quantitative form of the obstruction.
Let $M$ and $N$ be the first and the second sums in
\eqref{eq:sum}, respectively, without their coefficients.
Complete the $u_i$ to an orthonormal basis of $\mathfrak u$ by
vectors $v_\alpha\in\mathfrak u\cap\kal_\C$. Writing $\ad_{u_i}$ on $\mathfrak u$,
we have $-\tr(\ad_{u_i}\circ\ad_{u_i})=1$. Thus
\[
 \dim(E)=M+N+\sum_{i,\alpha}\|[u_i,v_\alpha]\|_Q^2=M+2N.
\]
For the last equality use $[u_i,v_\alpha]\in E_\C$ and
$Q([u_i,v_\alpha],u_j)=-Q([u_i,u_j],v_\alpha)$.
In particular, for the original Ricci tensor on $\m$ we have
\[
 \tr_{Q|_E}\big(\ric^b|_{E\times E}\big)
 \leq -\min\left\{\frac{1+3b^2}{4},\frac12\right\}\dim(E) .
\]
At $b=\pm1/\sqrt{3}$ the contraction is exactly $-\dim(E)/2$.
\end{remark}

\begin{example}\label{ex:split}
Let $G=\mathrm{SL}(n,\R)\times\R^2$, $n\geq2$, and let $H$ be
the subgroup of positive diagonal matrices of determinant one in
the first factor. Its Lie algebra $\h$ is the traceless diagonal
subalgebra. Take $a\in\h$ with distinct diagonal entries and let
$E$ be the subspace of matrices with zero diagonal. With
$Q(x,y)=-2n\tr(x\circ y)$ on $\mathfrak{sl}(n,\R)$, where $x,y$
are viewed as endomorphisms of $\R^n$, the two-cocycle
\[
 \sigma\big((x,u),(y,v)\big)=Q(a,[x,y])+\det(u,v)
\]
has radical $\h$ and is $\Ad(H)$-invariant. For any linear map
$\varphi\colon\R^2\to\h$ one can choose the reductive complement
\[
 \m_\varphi=(E\times\{0\})\oplus
            \{(\varphi(u),u)\mid u\in\R^2\}.
\]
The restriction of $\sigma$ to $\m_\varphi$ defines the same
invariant symplectic form on $G/H$ for every $\varphi$.

Here $\kal=\h$ is abelian. In the notation of
Remark~\ref{rem:bound}, each $v_\alpha$ acts trivially on
$\mathfrak u\cap\kal_\C$. Hence
$\sum_i\|[u_i,v_\alpha]\|_Q^2=-\tr(\ad_{v_\alpha}\circ\ad_{v_\alpha})=1$.
It follows that $N=n-1$ and $M=n(n-1)-2N=(n-1)(n-2)$.
We therefore obtain, for every $\varphi$,
\[
 \tr_{Q|_E}\big(\ric^b|_{E\times E}\big)
     =-(n-1)\left(1+\frac{(n-2)(1+3b^2)}{4}\right).
\]
Thus the contraction detects nonvanishing of the Ricci tensor even
when the complementary directions have nonzero diagonal components.
\end{example}

\subsection{Compact homogeneous spaces}

Zwart and Boothby \cite[Theorem~5.11]{ZB} describe the splitting
of a compact homogeneous symplectic space into semisimple and
solvable factors under their hypotheses. Here we need a statement
about the given transitive Lie algebra. The invariant complement
allows us to prove it directly. We use compactness twice, first
to bound a family of projections and then to find zeros of
Hamiltonian vector fields.

\begin{lemma}\label{lem:compact}
Suppose that $G/H$ is a compact reductive symplectic homogeneous
space and that $G$ acts almost effectively on $G/H$. Then the Lie
algebra $\g$ is reductive.
\end{lemma}

\begin{proof}
We first show that $[\g,\g]$ contains no nonzero abelian ideal
of $\g$. Let $\mathfrak a\subseteq[\g,\g]$ be an abelian ideal of
$\g$. Denote by
$p\colon\g\to\g$ the projection onto $\h$ along $\m$.
Since $p$ commutes with $\Ad(H)$, the map
\[
 G/H\longrightarrow\End(\g),\qquad
 gH\longmapsto\Ad_g\circ p\circ\Ad_{g^{-1}}
\]
is well defined. Its image is bounded by compactness. For every
$x\in\mathfrak a$, one has $[x,\g]\subseteq\mathfrak a$ and
$[x,\mathfrak a]=0$. Consequently $\ad_x\circ\ad_x=0$, and along
$\exp(tx)H$ this map takes the values
\[
             (I+t\ad_x)\circ p\circ(I-t\ad_x).
\]
A bounded polynomial in $t\in\R$ is constant. Its linear term
therefore vanishes, so $[\ad_x,p]=0$. In particular
\begin{equation}\label{eq:ideal}
 [\mathfrak a,\m]\subseteq\mathfrak a\cap\m .
\end{equation}

Every element of $[\g,\g]$ induces a Hamiltonian vector field on
$G/H$. Indeed for two symplectic vector fields $X,Y$, Cartan's
formula gives
$\iota_{[X,Y]}(\Omega)=(d\circ\iota_X\circ\iota_Y)(\Omega)$.
Such a Hamiltonian field vanishes at an extremum of its Hamiltonian.
Consequently, for an ideal $\mathfrak i$ of $\g$ one has
\[
 \mathfrak i\subseteq[\g,\g],\quad\mathfrak i\cap\h=0
       \quad\Longrightarrow\quad\mathfrak i=0 .
\]
Indeed, let
$x\in\mathfrak i$ and let $gH$ be a zero of the corresponding
fundamental field. Then $\Ad_{g^{-1}}(x)\in\h$. Since $G$ is connected,
$\mathfrak i$ is $\Ad(G)$-invariant. Thus
$\Ad_{g^{-1}}(x)\in\mathfrak i\cap\h=0$.

The subspace $\mathfrak a\cap\m$ is stable under $\h$ by
reductivity and under $\m$ by \eqref{eq:ideal}. It is therefore
an ideal of $\g$ disjoint from $\h$, so the preceding implication
gives $\mathfrak a\cap\m=0$. By \eqref{eq:ideal} we now have
$[\mathfrak a,\m]=0$. In particular $\mathfrak a\cap\h$ is an
ideal of $\g$, since it is stable under $\h$ and commutes with
$\m$. Almost effectivity forces $\mathfrak a\cap\h=0$. Applying
the implication to $\mathfrak a$ itself gives $\mathfrak a=0$.

Finally, let $\mathfrak r$ be the solvable radical of $\g$. If
$[\g,\mathfrak r]\ne0$, the last nonzero term of the derived series
of this solvable ideal is a nonzero abelian ideal of $\g$ contained
in $[\g,\g]$, a contradiction. Hence $\mathfrak r$ is central,
which proves the lemma.
\end{proof}

\begin{proof}[Proof of Corollary~\ref{cor:geom}]
Since $\nabla^b$ is $G$-invariant, its curvature and Ricci tensors
are determined by their values at the origin. By Nomizu's formulas
\cite{Nom}, these values are precisely \eqref{eq:curv} and
\eqref{eq:ricci}. Thus if $\g$ is reductive, the inclusion
$[\g,\g]\subseteq\h$ follows directly from Theorem~\ref{th:main}.

Suppose now that $G/H$ is compact. Let $N$ be the kernel of the
action of $G$ on $G/H$ and let $\mathfrak n$ be its Lie algebra.
Under $G/H=(G/N)/(H/N)$, the image of $\m$ in $\g/\mathfrak n$
is a reductive complement to $\h/\mathfrak n$. The projection maps
$\m$ isomorphically onto this complement. It preserves the projected
bracket and the action of $[x,y]_\h$ on $\m$, since
$[\mathfrak n,\m]\subseteq\mathfrak n\cap\m=0$.
Thus \eqref{eq:product}--\eqref{eq:ricci} are unchanged.
Lemma~\ref{lem:compact} and Theorem~\ref{th:main} applied to the
effective action give
$[\g/\mathfrak n,\g/\mathfrak n]\subseteq\h/\mathfrak n$.
Since $\mathfrak n\subseteq\h$, we again obtain $[\g,\g]\subseteq\h$.

In either case $\h$ is an ideal of $\g$. Connectedness of $G$
implies that $H^0$ is normal in $G$, and $G/H^0$ is a connected
Lie group with abelian Lie algebra. Hence $G/H^0$ is abelian.
In particular $[G,G]\subseteq H^0\subseteq H$, so $H$ is normal
and $G/H$ is abelian. The product in \eqref{eq:product} vanishes,
giving the usual flat connection in translation coordinates.
If $G/H$ is compact, it is a torus endowed with a translation-invariant
symplectic form.
\end{proof}

\section{The role of the isotropy and a four-dimensional example}
\label{sec:zero}

The proof of Theorem~\ref{th:zero} uses a different feature of the
zero--one connection. When the projected bracket satisfies Jacobi,
its curvature depends only on the isotropy component of the bracket
in $\g$. Under the compactness assumption on the linear isotropy,
this gives an algebraic curvature tensor on a Euclidean space in
the sense of \cite{BDNA}.

\begin{proof}[Proof of Theorem~\ref{th:zero}]
Choose an $\Ad(H)$-invariant inner product on $\m$ by averaging
over the compact closure of the isotropy representation. Set
\[
 B(x,y)(z)=[[x,y]_\h,z],\qquad
 \mathfrak b=\Span\{B(x,y)\mid x,y\in\m\}.
\]
Every element of $\mathfrak b$ is skew-adjoint with respect to the
chosen inner product. Since $[\,\cdot,\cdot\,]_\m$ is a Lie bracket,
$[\adm_x,\adm_y]=\adm_{[x,y]_\m}$. Since the map $F\mapsto-F^\adj$
preserves commutators, \eqref{eq:product-oper} for $b=1$ gives
$[\mathrm L^1_x,\mathrm L^1_y]=\mathrm L^1_{[x,y]_\m}$.
Thus the first two terms in \eqref{eq:curv} cancel and
\begin{equation}\label{eq:zero}
                      \Kc(x,y)=-B(x,y).
\end{equation}
The $\m$-component of the Jacobi identity in $\g$ now yields
\begin{equation}\label{eq:bianchi}
 B(x,y)(z)+B(y,z)(x)+B(z,x)(y)=0.
\end{equation}
Indeed the three terms involving only the projected bracket cancel
by hypothesis. Moreover, the equivariance of the projections onto
$\h$ and $\m$ implies
\begin{equation}\label{eq:equiv}
 [D,B(x,y)]=B\big(D(x),y\big)+B\big(x,D(y)\big),\qquad D\in\mathfrak b.
\end{equation}
In particular, $\mathfrak b$ is a Lie subalgebra of
$\mathfrak{so}(\m)$.

Consider the vector space $\mathfrak l=\m\oplus\mathfrak b$
endowed with the bracket
\begin{equation}\label{eq:auxiliary}
 [(x,D),(y,F)]_{\mathfrak l}
      =\big(D(y)-F(x),[D,F]-\Kc(x,y)\big).
\end{equation}
For three elements of $\m$, Jacobi is \eqref{eq:bianchi}. For
one element of $\mathfrak b$ and two of $\m$, it is
\eqref{eq:equiv}. The remaining cases follow from the operator
bracket and its action on $\m$. Thus $\mathfrak l$ is a Lie algebra
of the form considered in \cite[Theorem 1.1]{BDNA}. We give the
short Killing form argument for this particular case.

The summands $\m$ and $\mathfrak b$ are orthogonal for
$\kappa_{\mathfrak l}$, since $\ad_x$ is off-diagonal for $x\in\m$
and $\ad_D$ is block diagonal for $D\in\mathfrak b$. For
$x,y\in\m$, the restriction of $\ad_x\circ\ad_y$ to $\m$ maps
$z$ to $-B(y,z)(x)$. The other diagonal block maps $D$ to
$-B\big(x,D(y)\big)$. Its trace equals the trace on $\m$ of
$z\mapsto-B(x,z)(y)$, by interchanging the two factors
$D\mapsto D(y)$ and $z\mapsto-B(x,z)$. Hence
\begin{equation}\label{eq:killingaux}
 \kappa_{\mathfrak l}(x,y)=
          \ric^{0,1}(y,x)+\ric^{0,1}(x,y).
\end{equation}

If $\ric^{0,1}=0$, then \eqref{eq:killingaux} gives
$\kappa_{\mathfrak l}(\m,\m)=0$. Together with
$\kappa_{\mathfrak l}(\m,\mathfrak b)=0$ this places $\m$
in the radical of the Killing form. By invariance the radical
is an ideal, hence it contains $[\m,\m]_{\mathfrak l}=\mathfrak b$. On the other hand,
for any $0\ne D\in\mathfrak b$ one has
\[
 \kappa_{\mathfrak l}(D,D)
 =\tr_{\m}(D\circ D)+\tr_{\mathfrak b}
   \big((\ad_D|_{\mathfrak b})\circ(\ad_D|_{\mathfrak b})\big)<0.
\]
The first summand is strictly negative, and the second is
nonpositive since $(D,F)\mapsto-\tr_{\m}(D\circ F)$ is an invariant inner
product on $\mathfrak b$. We conclude that $\mathfrak b=0$.
Equation~\eqref{eq:zero} gives $\Kc=0$. The converse is immediate.
\end{proof}

We now construct the counterexample of Proposition~\ref{prop:exist}. The projected bracket and the
symplectic form are those of the four-dimensional nilpotent Lie
algebra in \cite[Example 4.9]{AD}. Varying the isotropy component
of a single bracket will allow us to compute the curvature of every
$\nabla^b$ on the same complement.

\begin{example}\label{ex:family}
For $t\in\R$ let $\g_t$ have basis $h,e_1,e_2,e_3,e_4$ and
nonzero brackets, up to skew-symmetry,
\begin{equation}\label{eq:example}
 [e_2,e_4]=e_1,\qquad [e_3,e_4]=e_2+t h,\qquad [h,e_4]=e_1 .
\end{equation}
The span of $h,e_1,e_2,e_3$ is an abelian ideal, and $e_4$ acts
on it by a nilpotent endomorphism. This gives a simply connected
nilpotent semidirect product $G_t=\R\ltimes\R^4$. The line
$H=\exp(\R h)$ in the abelian factor is closed and connected.
Thus $G_t/H$ is simply connected.

Take $\h=\R h$, $\m=\Span\{e_1,e_2,e_3,e_4\}$ and, in the
dual basis of $\m$, put
\[
              \omega=e^1\wedge e^4+e^2\wedge e^3 .
\]
The decomposition is reductive. The action of $h$ on $\m$ is
$Z=e_1\otimes e^4$, which is skew-adjoint for $\omega$.
Equation~\eqref{eq:closed} holds since the projected bracket of
two basis vectors pairs trivially with a third distinct basis
vector. Hence $\omega$ gives a $G_t$-invariant symplectic form.
The linear isotropy is $\{I+sZ\mid s\in\R\}$, which is unbounded.

Let $E_{ij}=e_i\otimes e^j$. Formula~\eqref{eq:product} gives
\begin{align*}
 \Lb_{e_1}&=0,&
 \Lb_{e_2}&=\tfrac{1+b}{2}E_{14},\\
 \Lb_{e_3}&=bE_{13}+\tfrac{1-b}{2}E_{24},&
 \Lb_{e_4}&=-\tfrac{1-b}{2}E_{12}-\tfrac{1+b}{2}E_{23}+bE_{34}.
\end{align*}
The only possibly nonzero commutator, up to sign, is
\[
 [\Lb_{e_3},\Lb_{e_4}]
        =\left(b^2+\frac{(1-b)^2}{4}\right)Z .
\]
Since $[e_3,e_4]_\m=e_2$ and $[e_3,e_4]_\h=t h$, it follows
from \eqref{eq:curv} that
\begin{equation}\label{eq:allcurv}
 K^b(e_3,e_4)=\left(\frac{5b^2-4b-1}{4}-t\right)Z.
\end{equation}
All other independent basis pairs have zero curvature.
For any $x,y\in\m$, the endomorphism $z\mapsto K^b(x,z)(y)$
has image contained in $\R e_1$ and vanishes on $e_1$.
Its square is therefore zero, and $\ric^b=0$ for every $b$ and $t$.

In particular,
\[
 \Ks(e_3,e_4)=-\left(\tfrac49+t\right)Z,\qquad
 \Kc(e_3,e_4)=-tZ .
\]
Thus $\nc$ is flat precisely at $t=0$, whereas $\ns$ is flat
precisely at $t=-4/9$. For every other $t$ both have nonzero
curvature.

We verify geodesic completeness directly. Let $g(s)$ be a horizontal
lift of a geodesic through $eH$ for the principal connection defined
by $\m$, and write its left logarithmic derivative as
$v(s)=\sum_i v_i(s)e_i\in\m$. In the corresponding moving frame
covariant differentiation is $w\mapsto\dot w+\Lb_v(w)$, since
$\Lb$ is the difference from the canonical connection of the
reductive decomposition. Thus the equation $\dot v=-\Lb_v(v)$ reads
\begin{equation}\label{eq:geodesic}
 \begin{aligned}
 \dot v_4&=0,&\dot v_3&=-b v_4^2,\\
 \dot v_2&=b v_3 v_4,&\dot v_1&=-b(v_2v_4+v_3^2).
 \end{aligned}
\end{equation}
Successive integration gives polynomial functions of $s$ for all
initial values. To recover the lift, solve
$\dot g=(d\ell_g)_e(v)$, where $\ell_g$ is left translation in $G_t$.
On each bounded time interval the speed is bounded in a complete
left-invariant Riemannian metric on $G_t$. The lift therefore extends
for all time, as does its projection. Transitivity gives completeness
at every initial point.
\end{example}

\begin{proof}[Proof of Proposition~\ref{prop:exist}]
Take $t=-1$ in Example~\ref{ex:family}. The derived ideal is spanned
by $e_1$ and $e_2-h$, both central by \eqref{eq:example}. Hence
$G_{-1}$ is two-step nilpotent. The coefficient in
\eqref{eq:allcurv} becomes
\[
        \frac{5b^2-4b+3}{4}
         =\frac54\left(b-\frac25\right)^2+\frac{11}{20}>0 .
\]
Thus none of the connections is flat, although all of them are
Ricci-flat and complete.

Finally, in dimension two, for a basis $e,f$ with dual basis
$e^*,f^*$, the convention \eqref{eq:ricci} gives
\[
 \ric(e,y)=f^*\big(K(e,f)(y)\big),\qquad
 \ric(f,y)=-e^*\big(K(e,f)(y)\big).
\]
The two components determine $K(e,f)(y)$ for every $y$. Therefore
Ricci-flatness implies flatness in dimension two. Since a symplectic
space has even dimension, the example is of minimal dimension.
\end{proof}

In Example~\ref{ex:family} the projected bracket satisfies Jacobi,
but the isotropy representation has noncompact closure. For $t\ne0$
the zero--one connection is Ricci-flat and has nonzero curvature.
Thus the compactness assumption cannot be omitted. For $\ns$, even
trivial isotropy does not suffice. Indeed the simply connected Lie
group with Lie algebra $(\m,[\,\cdot,\cdot\,]_\m)$ from the same
example has natural curvature given by $t=0$ and $b=1/3$
in \eqref{eq:allcurv}.

\section{The zero--one connection without the Jacobi hypothesis}
\label{sec:without}

Without the Jacobi identity for the projected bracket,
\eqref{eq:zero} need no longer hold. We instead compute the Ricci tensor
directly from the isotropy component of $[x,y]$. The resulting
formula has two terms. Their possible cancellation accounts for
the dependence on the complement.

\subsection{A formula for the Ricci tensor}

Choose a basis $h_1,\ldots,h_r$ of $\h$. Define endomorphisms
$D_i$ and $C_i$ of $\m$ by
\begin{equation}\label{eq:components}
 D_i(x)=[h_i,x],\qquad
 [x,y]_\h=\sum_{i=1}^r\omega\big(C_i(x),y\big)h_i .
\end{equation}
The operators $D_i$ are skew-adjoint for $\omega$ by
\eqref{eq:inv}. Each $C_i$ is well defined by nondegeneracy of
$\omega$ and is self-adjoint for $\omega$ since the bracket is
alternating.

\begin{lemma}\label{lem:components}
For $x,y,z\in\m$ one has
\begin{align}
 \Kc(x,y)(z)
 &=\sum_i\Big\{\omega\big(D_i(x),z\big)C_i(y)
             -\omega\big(D_i(y),z\big)C_i(x)\Big\},\label{eq:KC}\\
 \ric^{0,1}(x,y)
 &=\sum_i\omega\Big(
  \big(\tr(C_i)D_i-D_i\circ C_i\big)(x),y\Big).\label{eq:RC}
\end{align}
\end{lemma}

\begin{proof}
In the notation of Abouqateb and Dani \cite[Proposition 3.2]{AD},
put $D_{x,y}(u)=[[x,u]_\h,y]$. Their curvature formula gives
$\Kc(x,y)=D_{x,y}^\adj-D_{y,x}^\adj$. By \eqref{eq:components},
\[
 \omega\big(D_{x,y}^\adj(z),u\big)
 =\omega\big(z,D_{x,y}(u)\big)
 =\sum_i\omega\big(z,D_i(y)\big)\omega\big(C_i(x),u\big).
\]
Interchanging $x$ and $y$ and subtracting proves \eqref{eq:KC}.
For fixed $x,y$, the endomorphism whose trace we need is
\[
 z\longmapsto\sum_i\Big\{\omega\big(D_i(x),y\big)C_i(z)
                  -\omega\big(D_i(z),y\big)C_i(x)\Big\}.
\]
For each $i$, the trace of
$z\mapsto\omega\big(D_i(z),y\big)C_i(x)$ is
$\omega\big(D_i(C_i(x)),y\big)$, by the identity
$\tr(v\otimes\alpha)=\alpha(v)$. This gives \eqref{eq:RC}.
\end{proof}

For later use, consider the case $\h=\R h$. Write $D$ and $C$
for the corresponding operators. Formula~\eqref{eq:RC} gives
\begin{equation}\label{eq:line}
 \ric^{0,1}=0
 \quad\Longleftrightarrow\quad
 D\circ C=\tr(C)D .
\end{equation}
If $D$ is invertible, then $C=\tr(C)I$. Taking the trace gives
$(\dim(\m)-1)\tr(C)=0$, and hence $C=0$. Thus in this case
Ricci-flatness implies flatness without any compactness hypothesis.

\subsection{The complement defined by the Killing form}

\begin{proof}[Proof of Theorem~\ref{th:orthogonal}]
We write $Q=-\kappa_\g$ throughout this proof. We shall first
show that $Q|_\h$ is positive definite. We then use the Ricci equation
to prove $Q([\h,\m],\m)=0$. By invariance, this will give
$Q(\h,[\m,\m])=0$, as required.

\smallskip
\noindent\emph{Choice of complement.}
Almost effectivity
makes the map $a\mapsto\ad_a|_\m$ on $\h$ injective. Indeed, its
kernel is an ideal of $\h$ commuting with $\m$, hence an ideal of
$\g$ contained in $\h$. By averaging, choose an inner product on
$\m$ for which the linear isotropy acts by isometries. The resulting
injection of $\h$ into $\mathfrak{so}(\m)$ gives $\h$ the invariant
inner product
\[
 (a,b)\longmapsto-\tr_\m\big((\ad_a|_\m)\circ(\ad_b|_\m)\big).
\]
Thus $\ad_a$ is skew-adjoint on both summands for these inner
products. For $a\ne0$ in $\h$ it is nonzero on $\m$, whence
$Q(a,a)>0$. This argument applies to any original reductive
complement. We now take $\m=\h^{\perp_Q}$, which is complementary
to $\h$ and $\Ad(H)$-invariant.

\smallskip
\noindent\emph{The equation imposed by Ricci-flatness.}
Choose a $Q$-orthonormal basis $h_1,\ldots,h_r$ of $\h$. By
\eqref{eq:components}, orthogonality and invariance of $Q$ give
\[
 \omega\big(C_i(x),y\big)
   =Q([x,y]_\h,h_i)=Q([x,y],h_i)=Q(D_i(x),y).
\]
Assume $\ric^{0,1}=0$ and set $a=\sum_i\tr(C_i)h_i\in\h$.
Using \eqref{eq:RC} and the skew-adjointness of $D_i$ for $\omega$,
we obtain
\begin{equation}\label{eq:casimir}
\begin{aligned}
 \omega([a,x],y)
 &=\sum_i\omega\big(D_i(C_i(x)),y\big)\\
 &=-\sum_i\omega\big(C_i(x),D_i(y)\big)
  =-\sum_i Q\big(D_i(x),D_i(y)\big).
\end{aligned}
\end{equation}
The restriction of $Q$ to $\m$ can be indefinite or degenerate.
To use \eqref{eq:casimir} we first prove $a=0$.

\smallskip
\noindent\emph{Exclusion of semisimple ideals.}
We claim that $\g$ has no nonzero semisimple ideal. Let
$\mathfrak l$ be such an ideal. The restriction of $\kappa_\g$
to $\mathfrak l$ is its Killing form, since $\mathfrak l$ acts
trivially on $\g/\mathfrak l$. It follows by invariance that
$\g=\mathfrak l\oplus\mathfrak l^{\perp_Q}$ is a direct sum of
commuting ideals. The extension $\sigma$ of $\omega$ by zero on
$\h$ has no mixed term in this decomposition. Indeed,
$\mathfrak l=[\mathfrak l,\mathfrak l]$ and the cocycle identity
gives $\sigma([\mathfrak l,\mathfrak l],\mathfrak l^{\perp_Q})=0$.
Consequently its radical $\h$ splits along the two ideals, and
so does $\m=\h^{\perp_Q}$.

For $x\in\m\cap\mathfrak l$ and $y\in\m\cap\mathfrak l^{\perp_Q}$,
the first term of \eqref{eq:product} vanishes because $[x,y]=0$.
The second also vanishes because $[x,z]_\m\in\mathfrak l$ and the
two summands are $\omega$-orthogonal. Each product therefore
preserves its own summand and the mixed products vanish. For
$x,y\in\m\cap\mathfrak l$, the map $z\mapsto\Kc(x,z)(y)$ vanishes
on the other summand by \eqref{eq:curv}. Taking its trace over
$\m$ gives exactly the Ricci tensor for the decomposition of
$\mathfrak l$.
Theorem~\ref{th:main}, applied to
$\mathfrak l=(\h\cap\mathfrak l)\oplus(\m\cap\mathfrak l)$,
gives $\mathfrak l=[\mathfrak l,\mathfrak l]\subseteq\h$.
Almost effectivity proves the claim.

\smallskip
\noindent\emph{Vanishing of $a$.}
The solvable radical $\mathfrak r$ is the orthogonal complement of
$[\g,\g]$ with respect to the Killing form
\cite[Chapter 4, Theorem 3.3.1]{Milicic}. It follows that
\[
 [\g,\mathfrak r]\subseteq\rad(\kappa_\g)\subseteq\m .
\]
Indeed, for $x,y\in\g$ and $u\in\mathfrak r$, invariance gives
$\kappa_\g([x,u],y)=\kappa_\g(u,[y,x])=0$. The second inclusion
follows from the choice of $\m$.
Now $[\g,\mathfrak r]$ is an ideal. Thus for $x$ in this ideal
each $D_i(x)$ belongs to $\rad(\kappa_\g)$, and the right-hand
side of \eqref{eq:casimir} is zero for every $y\in\m$.
Nondegeneracy of $\omega$ gives $[a,[\g,\mathfrak r]]=0$. Thus $\ad_a\circ\ad_a$ vanishes on
$\mathfrak r$. Since $\ad_a$ is skew-adjoint for an inner product
on $\g$, its kernel equals the kernel of its square. We obtain
$[a,\mathfrak r]=0$.

To see why this forces $a=0$, let $\mathfrak c$ be the centralizer
of $\mathfrak r$ in $\g$. It is an ideal, and its image in
$\g/\mathfrak r$ is a semisimple ideal. The solvable radical of $\mathfrak c$ maps to a solvable ideal
of this semisimple image, so it is contained in
$\mathfrak c\cap\mathfrak r$. This intersection is central in
$\mathfrak c$ by definition. Hence $\mathfrak c$ is reductive
and $[\mathfrak c,\mathfrak c]$ is semisimple. It is also an
ideal of $\g$ by Jacobi.
By the preceding claim it vanishes. Hence $\mathfrak c$ is an
abelian ideal and is contained in $\mathfrak r$. In particular
$a\in\mathfrak r$ and $[a,\g]\subseteq\mathfrak r$. Once again
$\ad_a\circ\ad_a=0$, now on all of $\g$, so $\ad_a=0$.
Faithfulness on $\h$ gives $a=0$.

\smallskip
\noindent\emph{Conclusion.}
For an invariant inner product on $\m$, the self-adjoint operator
$P=-\sum_iD_i\circ D_i$ satisfies
\[
 \langle P(x),x\rangle=\sum_i\|D_i(x)\|^2,\qquad
 \ker(P)=\bigcap_i\ker(D_i).
\]
As each $D_i$ is skew-adjoint, $\ker(D_i)^\perp=\operatorname{im}(D_i)$.
Taking orthogonal complements gives
$\operatorname{im}(P)=\ker(P)^\perp=\sum_i\operatorname{im}(D_i)$.
Since $a=0$, the skew-adjointness of the $D_i$ for $Q$ and
\eqref{eq:casimir} give
\[
 Q(P(x),y)=\sum_i Q\big(D_i(x),D_i(y)\big)=0
       \qquad (x,y\in\m).
\]
Thus $Q([\h,\m],\m)=0$, because $[\h,\m]=\operatorname{im}(P)$.
Invariance now yields $Q(\h,[\m,\m])=0$, so $[\m,\m]\subseteq\m$.
All the $C_i$ vanish by \eqref{eq:components} and therefore
$\Kc=0$ by \eqref{eq:KC}. The converse follows by contraction.
\end{proof}

\begin{corollary}\label{cor:unique}
Under the almost effectivity and compactness assumptions of
Theorem~\ref{th:orthogonal}, suppose that there is no nonzero
$\h$-equivariant linear map from $\m$ to $\h$. Then
$\ric^{0,1}=0$ implies $\Kc=0$ for the given complement.
This holds, in particular, if $\h$ is abelian and
$\m^\h=\{x\in\m\mid[\h,x]=0\}=0$.
\end{corollary}

\begin{proof}
The projection onto $\h$ along $\h^{\perp_{\kappa_\g}}$ is
$\h$-equivariant. Its restriction to $\m$ must vanish, so the
two complements coincide. If $\h$ is abelian, any such map
annihilates $[\h,\m]=(\m^\h)^\perp$ for an invariant inner product.
\end{proof}
\subsection{Two examples with circle isotropy}

In each example we keep the group, the isotropy subgroup and the
symplectic form fixed, and vary only the reductive complement. We
use $e^j$ for the dual covectors of the indicated basis of the
complement. In both cases the parameter $t=0$ gives the complement
orthogonal to $\h$ for the Killing form. Indeed, in the bases below $\kappa_\g(h,h)=-2$,
$\kappa_\g(h,e_2)=-2t$ and $\kappa_\g(h,e_j)=0$ for $j\ne2$.

\needspace{14\baselineskip}
\begin{example}\label{ex:fourcircle}
Let $G=\mathrm{Aff}^+(\R)\times\mathrm{SO}(3)$ and take
$H=\mathrm{SO}(2)$ in the second factor. Thus
$G/H$ is diffeomorphic to $\R^2\times S^2$.
Choose a basis $p,q$ of the first Lie algebra with $[p,q]=q$
and a basis $h,u,v$ of the second with
\[
       [h,u]=v,\quad [h,v]=-u,\quad [u,v]=h,\qquad \h=\R h.
\]
For $t\in\R$, let $\m_t$ be spanned by
\[
          e_1=p,\quad e_2=q+t h,\quad e_3=u,\quad e_4=v.
\]
This complement is $\Ad(H)$-invariant. The form
$\omega=e^1\wedge e^2+e^3\wedge e^4$ comes from the product of
the invariant area forms on the two factors of the quotient.
Indeed the images of the four vectors in $\g/\h$ are independent
of $t$. The brackets between basis vectors of $\m_t$ are
\begin{equation}\label{eq:fourcircle}
 \begin{aligned}
 \relax [e_1,e_2]&=e_2-t h, & [e_3,e_4]&=h,\\
 [e_2,e_3]&=t e_4,   & [e_2,e_4]&=-t e_3,
 \end{aligned}
\end{equation}
with the others zero up to skew-symmetry. In particular,
\[
 [[e_1,e_2]_{\m_t},e_3]_{\m_t}
 +[[e_2,e_3]_{\m_t},e_1]_{\m_t}
 +[[e_3,e_1]_{\m_t},e_2]_{\m_t}=t e_4 .
\]
Thus the projected bracket fails Jacobi whenever $t\ne0$.

Here $D$ vanishes on $e_1,e_2$ and
$D(e_3)=e_4$, $D(e_4)=-e_3$. Reading off the coefficients of $h$
in \eqref{eq:fourcircle} gives
\[
 \omega\big(C(\,\cdot\,),\,\cdot\,\big)
    =-t e^1\wedge e^2+e^3\wedge e^4,\qquad
 C=\operatorname{diag}(-t,-t,1,1).
\]
In particular $\tr(C)=2-2t$ and $D\circ C=D$.
Equations~\eqref{eq:KC} and \eqref{eq:RC} now give
\begin{equation}\label{eq:fouranswer}
 \ric^{0,1}=(2t-1)(e^3\otimes e^3+e^4\otimes e^4),\qquad
 \Kc(e_3,e_4)(e_3)=-e_4 .
\end{equation}
One can see the cancellation directly. The map
$z\mapsto\Kc(e_3,z)(e_3)$ has diagonal entries $t,t,0,-1$.
At $t=\tfrac12$ the two complementary directions cancel the
contribution from the sphere in the trace. The curvature on the
sphere directions is unchanged.
\end{example}

At $t=\tfrac12$ the zero--one connection is Ricci-flat and nonflat,
although $H$ is compact. Thus the projected Jacobi identity cannot
simply be dropped from Theorem~\ref{th:zero}. This example is
incomplete. The next one shows that the implication can also fail
for a complete connection.

\begin{example}\label{ex:sixcircle}
Let $N$ be the simply connected nilpotent Lie group with Lie
algebra spanned by $p,q,r,s$ and sole nonzero bracket $[p,r]=q$,
up to skew-symmetry. Let
\[
 G=N\times\big(\R^2\rtimes\mathrm{SO}(2)\big),\qquad
 H=\mathrm{SO}(2).
\]
The quotient is $N\times\R^2$, hence simply connected. Write $u,v$
for the standard translation vectors and $h$ for the generator of
rotations, so $[h,u]=v$, $[h,v]=-u$ and $[u,v]=0$. Take
\[
 \m_t=\Span\{e_1,\dots,e_6\},\quad
 (e_1,\dots,e_6)=(p,q+t h,r,s,u,v).
\]
This is again an $\Ad(H)$-invariant complement. The nonzero
brackets between its basis vectors, up to skew-symmetry, are
\begin{equation}\label{eq:sixcircle}
 [e_1,e_3]=e_2-t h,\qquad [e_2,e_5]=t e_6,\qquad
 [e_2,e_6]=-t e_5 .
\end{equation}
The two-form
$\omega=e^1\wedge e^2+e^3\wedge e^4+e^5\wedge e^6$
is the sum of a left-invariant symplectic form on $N$ and the
standard area form on $\R^2$. On $N$ the only nonzero differential
of a basis covector is $d e^2=-e^1\wedge e^3$, which proves
closedness there. The projected Jacobi sum on $e_1,e_3,e_5$ is
$t e_6$.

The generator $D$ acts only on the last plane. Since the isotropy
component of the bracket is $-t(e^1\wedge e^3)h$, the only possibly
nonzero values of $C$ are
\[
                  C(e_1)=t e_4,\qquad C(e_3)=-t e_2 .
\]
Since $D\circ C=0$ and $\tr(C)=0$, the two terms of
\eqref{eq:RC} vanish separately. We obtain
\begin{equation}\label{eq:sixanswer}
       \ric^{0,1}=0,\qquad \Kc(e_5,e_1)(e_5)=-t e_4.
\end{equation}
In particular, the zero--one connection is flat for $t=0$ and
Ricci-flat but nonflat for every $t\ne0$.

It remains to verify completeness. Write
$x=\sum_{j=1}^6 x_j e_j$ for the left logarithmic derivative
of a horizontal lift. As in Example~\ref{ex:family}, on any reductive complement $\m$
the geodesic equation for $\nc$ is $\dot x=-\mathrm L^1_x(x)$, or
equivalently
\begin{equation}\label{eq:01geod}
 \omega(\dot x,y)=\omega(x,[x,y]_\m)\qquad(y\in\m).
\end{equation}
For $\m=\m_t$, substitution of \eqref{eq:sixcircle} gives
\[
 \begin{aligned}
 \dot x_1&=-t(x_5^2+x_6^2),& \dot x_3&=0,&
 \dot x_5&=t x_2 x_6,\\
 \dot x_2&=x_1x_3,& \dot x_4&=-x_1^2,&
 \dot x_6&=-t x_2 x_5 .
 \end{aligned}
\]
The last column gives $x_5^2+x_6^2=\mathrm{constant}$. Thus $x_1$
is affine in time, $x_3$ is constant, and $x_2,x_4$ are obtained
by integrating polynomials. The last two components rotate with
angular velocity $-t x_2$ and exist for all time. The lift extends
by the bounded-speed argument of Example~\ref{ex:family}.
\end{example}
\subsection{The dimension bound for complete connections}

\begin{proof}[Proof of Proposition~\ref{prop:sharp}]
The two-dimensional argument at the end of the proof of
Proposition~\ref{prop:exist} and Example~\ref{ex:fourcircle}
give the first bound. In view of Example~\ref{ex:sixcircle},
it suffices to show that a Ricci-flat, nonflat zero--one
connection in dimension four is necessarily incomplete when
the linear isotropy has compact closure.

Pass to the effective action as in the proof of
Corollary~\ref{cor:geom}. This leaves the connection unchanged.
We identify $\h$ with its action on $\m$. If $\h=0$, then
\eqref{eq:KC} gives $\Kc=0$. Thus $\h\ne0$. Choose an invariant
inner product on $\m$ and a compatible invariant complex structure.
For instance, if $\omega(x,y)=\langle A(x),y\rangle$, then
$A\circ(-A\circ A)^{-1/2}$ is such a complex structure.
We may therefore regard $\h$ as a subalgebra of $\mathfrak u(2)$.

If $\h$ is nonabelian, choose $0\ne D\in[\h,\h]$. As a complex
matrix, $D$ is skew-Hermitian and traceless. Its eigenvalues are
$i\lambda,-i\lambda$ with $\lambda>0$, so
$\exp(\pi D/\lambda)=-I$. Equivariance of the projected bracket
then gives $[x,y]_\m=[-x,-y]_\m=-[x,y]_\m$. Hence the projected
bracket is zero, and Theorem~\ref{th:zero} contradicts nonflatness.

Suppose, therefore, that $\h$ is abelian. By
Corollary~\ref{cor:unique}, the fixed space $F=\m^\h$ is nonzero.
It is a proper complex subspace, so $\dim_\R(F)=2$. Its orthogonal
complement $V$ is also a complex line. Since the action on $V$
is faithful, $\h$ embeds in $\mathfrak u(1)$ and has dimension one.
Choose a generator $h$ and write $D=\ad_h|_\m$. The decomposition $\m=F\oplus V$ is symplectically
orthogonal, since $\omega(F,[\h,V])=0$ and $[\h,V]=V$.

Since $F$ is fixed by $\h$, Jacobi gives $[F,F]\subseteq F\oplus\h$.
Also $[F,V]=[F,[\h,V]]\subseteq[\h,\g]=V$, since $\h$ is abelian.
For $p\in F$, the restriction $\ad_p|_V$ commutes with the rotation
generator $D|_V$. All such endomorphisms of a real plane are linear
combinations of $I$ and $D|_V$, so they commute with one another.
Jacobi in $\g$ gives
\[
 \ad_{[p,q]}|_V=[\ad_p|_V,\ad_q|_V]=0,\qquad p,q\in F .
\]
If $[F,F]_\m=0$, faithfulness on $V$ therefore implies $[F,F]=0$.
In that case $[\,\cdot,\cdot\,]_\h$ is supported on $V\times V$.
The operator $C$ of \eqref{eq:components} vanishes on $F$ and is
a scalar $cI$ on $V$, since alternating forms on a plane are
proportional. Equation~\eqref{eq:line} gives $cD=2cD$, so $c=0$
and \eqref{eq:KC} gives flatness, a contradiction.

\needspace{12\baselineskip}
It follows that $[F,F]_\m\ne0$. Choose a basis $p,q$ of $F$ with
$[p,q]_\m=q$ and $\omega(p,q)=1$. Indeed, take $q$ on the line
$[F,F]_\m$, normalize $p$ by the bracket, and then rescale $q$
by the area form. For $x\in F$ and $y\in V$, the right-hand side of
\eqref{eq:01geod} vanishes since $[F,V]\subseteq V$ and
$\omega(F,V)=0$. Thus $\dot x\in F$ whenever $x\in F$.
For $x=u p+v q$ the two brackets are $[x,q]_\m=u q$ and
$[x,p]_\m=-v q$. Pairing \eqref{eq:01geod} with $q$ and $p$ gives
\[
                        \dot u=u^2,\qquad \dot v=u v .
\]
With $x(0)=p$ we obtain $x(s)=p/(1-s)$ for $0\le s<1$.
The horizontal lift through the identity is
$\exp(-\log(1-s)\,p)$. Its projection has speed
$\|p\|/(1-s)$ in the invariant Riemannian metric defined by the
chosen inner product. It cannot extend smoothly to $s=1$.
This proves incompleteness and completes the proof.
\end{proof}

\appendix
\renewcommand{\thetheorem}{\Alph{section}.\arabic{theorem}}
\renewcommand{\theequation}{\Alph{section}.\arabic{equation}}
\section{Symplectic connections of Ricci type}\label{app:ricci}

The Ricci tensor is a contraction of the curvature. For a symplectic
connection one can recover a distinguished part of the curvature
from this contraction. We recall the formula in the convention
of \eqref{eq:ricci} and explain what is lost in taking the trace.

Let $\nabla$ be a torsion-free connection on a symplectic manifold
$(M,\Omega)$ with $\nabla\Omega=0$. Fix $p\in M$, put $V=T_pM$,
$\omega=\Omega_p$ and $\dim(V)=2n\geq4$. Write $K$ for the curvature
at $p$ and set
\[
 R(x,y,z,u)=\omega\big(K(x,y)(z),u\big),\qquad
 r(x,y)=\tr\big(z\mapsto K(x,z)(y)\big).
\]
Since $K(x,y)$ is skew-adjoint for $\omega$, it has trace zero.
The first Bianchi identity therefore gives
$r(x,y)-r(y,x)=\tr(K(x,y))=0$.

Following \cite[Eq.~(1.1)]{CGHR}, we associate to each symmetric
bilinear form $s$ on $V$ the tensor
\begin{equation}\label{eq:ricci-part}
\begin{aligned}
 E_s(x,y,z,u)=-\frac{1}{2(n+1)}\Big\{&
    2\omega(x,y)s(z,u)\\
 &+\omega(x,z)s(y,u)+\omega(x,u)s(y,z)\\
 &-\omega(y,z)s(x,u)-\omega(y,u)s(x,z)\Big\}.
\end{aligned}
\end{equation}
Like $R$, this tensor is alternating in $x,y$ and symmetric in $z,u$.
Its cyclic sum in $x,y,z$ vanishes by the symmetry of $s$.

To check the coefficient in \eqref{eq:ricci-part}, take bases
$\{u_i\}$ and $\{v_i\}$ of $V$ with $\omega(u_i,v_j)=\delta_{ij}$.
For $F\in\End(V)$ we have $\tr(F)=\sum_i\omega(F(u_i),v_i)$.
We use the identities
\[
 \sum_i\omega(x,v_i)u_i=x,\qquad
 \sum_i\omega(x,u_i)v_i=-x,\qquad
 \sum_i s(u_i,v_i)=0.
\]
The last equality pairs the symmetric matrix of $s$ with the
skew-symmetric inverse of the matrix of $\omega$. Contracting the
five terms in braces in \eqref{eq:ricci-part}, in order, gives
\[
 \sum_i E_s(x,u_i,y,v_i)
 =-\frac{-2+0+1-1-2n}{2(n+1)}\,s(x,y)=s(x,y).
\]
Thus $E_s$ has Ricci tensor $s$.

In particular, $R$ and $E_r$ have the same Ricci tensor.
Their difference is the \emph{symplectic Weyl tensor} $W$.
We obtain the standard decomposition \cite{BCGRS}
\begin{equation}\label{eq:weyl}
 R=E_r+W,\qquad \sum_i W(x,u_i,y,v_i)=0.
\end{equation}
When $r=0$, the decomposition reduces to $R=W$. A connection is
\emph{of Ricci type} if $W=0$, so that $R=E_r$. These two conditions
can hold simultaneously only when $R=0$.

\begin{proposition}\label{prop:ricci-type}
A symplectic connection of Ricci type is Ricci-flat if and only if
it is flat.
\end{proposition}
\begin{proof}
If $r=0$, then $E_r=0$ by \eqref{eq:ricci-part}. Since $W=0$ by
hypothesis, \eqref{eq:weyl} gives $R=0$. Nondegeneracy of $\omega$
implies $K=0$. Conversely, $K=0$ implies $r=0$ by contraction.
\end{proof}

In dimension two the Ricci tensor already determines the curvature
of any affine connection, as shown at the end of the proof of
Proposition~\ref{prop:exist}.

\smallskip
\noindent\emph{Application to the natural connection.}
In Example~\ref{ex:family} take $t=-1$ and $b=1/3$. Then
$\ric^{\mathbf s}=0$, so $R=W$. Nevertheless, \eqref{eq:allcurv}
and $\omega(e_1,e_4)=1$ give
\[
 W(e_3,e_4,e_4,e_4)=\omega\big(\Ks(e_3,e_4)(e_4),e_4\big)
                   =\tfrac59 .
\]
Thus the curvature of $\ns$ in this example is entirely its Weyl
part. The decomposition requires $\nabla\Omega=0$, which need
not hold for the zero--one connection $\nc$.

\needspace{23\baselineskip}

\end{document}